\documentclass{amsart}
\usepackage[T1]{fontenc}
\usepackage[utf8]{inputenc}
\usepackage{amsmath,amsfonts,amsthm, amssymb}
\usepackage[all]{xy}
\usepackage[]{graphicx}
\usepackage{tikz}
\usepackage{hyperref}
\hypersetup{
	colorlinks=true,
	linkcolor=black,
	filecolor=magenta,      
	urlcolor=cyan,
	citecolor=blue,
}

\usepackage{faktor}
\usepackage{mathtools} 
\usepackage{tikz-cd}
\usepackage{mathrsfs}
\usepackage{cleveref}
\usepackage{mathabx}
\usepackage{extarrows}
\usepackage{enumitem}   
\usepackage{amsthm}

\theoremstyle{plain}
\newtheorem{theorem}{Theorem}[section]

\newtheorem{lemma}[theorem]{Lemma}
\newtheorem{proposition}[theorem]{Proposition}
\newtheorem{corollary}[theorem]{Corollary}
\newtheorem{example}[theorem]{Example}

\newtheorem*{genericthm*}{\thistheoremname}
\newcommand{\thistheoremname}{}
\newenvironment{namedthm*}[1]
  {\renewcommand{\thistheoremname}{#1}
   \begin{genericthm*}}
  {\end{genericthm*}}

  \newtheorem{mainthm}{Theorem}

\newtheoremstyle{named} 
{}{}                  
{\itshape}            
{}                    
{\bfseries}           
{.}                   
{.5em}                
{\thmname{#1}\thmnumber{ #2}\thmnote{ \textnormal{#3}}}  

\theoremstyle{named}

\theoremstyle{remark}

\newtheorem{notation}[theorem]{Notation}

\newcommand{\OO}{\mathcal O}
\newcommand{\Gm}{\mathbb G_m}
\newcommand{\PP}{\mathbb P}
\newcommand{\Q}{\mathbb Q}
\newcommand{\N}{\mathbb N}
\newcommand{\Z}{\mathbb Z}

\newcommand{\bK}{\overline K}
\newcommand{\Norm}[2]{\operatorname{N}_{#1/#2}}

\DeclareMathOperator{\rk}{rk}
\DeclareMathOperator{\divi}{div}
\DeclareMathOperator{\lcm}{lcm}

\DeclareMathOperator{\rad}{rad}

\DeclareMathOperator{\spec}{Spec}
\DeclareMathOperator{\OKS}{\mathcal{O}_{K, S}}

\newcommand{\I}{\mathcal I}

\title[Integral points for some families of elliptic curves]{Lang conjecture on the number of integral points for some families of elliptic curves}
\author{Camille Amoyal}
\email{camille.amoyal@cyu.fr}
\date{\today}

\begin{document}

\begin{abstract}
In this article, we apply a theorem of Han-Luo-Yu establishing the uniform Mordell-Lang conjecture for semiabelian varieties to derive bounds for the number of integral points on elliptic curves. In particular, for certain families of elliptic curves, including the Legendre family, we obtain bounds of the form predicted by Lang's conjecture.
\end{abstract}

\maketitle

\tableofcontents

\section{Introduction}

Let $K$ be a number field and denote by $M_K$ (resp. $M_K^\infty$) the set of places (resp. archimedean places) of $K$. Let $S \subseteq M_K$ be a finite subset containing $M_K^\infty$.

Recall that a quasi-minimal Weierstrass model of an
elliptic curve $E/K$ is an equation:
\[
E:y^2=x^3+Ax+B,\qquad A,B\in\OO_K
\]
for which $\left|\Norm{K}{\Q}\Delta_{(A,B)}\right|$ is minimal among all integral short Weierstrass models of $E/K$, where $\Delta_{(A,B)}=-16(4A^3+27B^2)$.

Lang conjectured the following bound for the number of integral points on elliptic curves:

\begin{namedthm*}{Lang's conjecture}{(\cite{LangElliptic}, \cite{SilvermanCatalan})}
     \label{intro:LangConjectureIntegral}
        Let $K/\Q$ be a finite extension, and let $S \subseteq M_K$ be a finite subset containing all the archimedean places. \\
        There is a constant $c(K) > 0$ such that, for any elliptic curve $E/K$ given by a quasi-minimal Weierstrass model, the following bound holds:
        $$\# \{ P \in E(K) \; | \; x(P) \in \OO_{K, S} \} \leq c(K)^{1+\#S+\rk_{\Z}(E(K))}$$
\end{namedthm*}

In this article, we say that a family of elliptic curves $\mathcal{E}$ defined over $K$ and equipped with fixed integral Weierstrass models (not necessarily quasi-minimal), satisfies Lang’s conjecture for integral points if there is a constant $c(K) > 0$ such that for all $E/K$ in $\mathcal{E}$ we have:
\[
    \#E(\mathcal{O}_{K,S}) \leq c(K)^{1+\#S+\rk_{\Z}(E(K))}
\]
Here, $S$-integrality is understood with respect to the chosen integral model.

Several results towards Lang's conjecture have been established
by Silverman (\cite{SilvermanCatalan}), Gross-Silverman (\cite{GrossSilverman}), and Hindry-Silverman (\cite{hindrysilverman}). In particular, assuming Szpiro's conjecture
or, a fortiori, the $abc$ conjecture, the result of Hindry-Silverman (\cite{hindrysilverman}) proves Lang's conjecture. More precisely, by the results of Hindry-Silverman, Lang's conjecture follows from a weak form of Szpiro's conjecture asserting that the Szpiro ratio is bounded by a constant $c(K)>0$ depending only on $K$, or from an analogous weak form of the $abc$ conjecture.

In this article, we use the recent result of Han-Luo-Yu (\cite{HLY}) on the uniform Mordell–Lang theorem for semiabelian varieties to study Lang’s conjecture on integral points for some families of elliptic curves. The strategy relies on finite morphisms $\pi\colon C\to E$ and suitably chosen rational functions $f$ on $C$, where $C$ may be $E$ itself or an auxiliary curve. Together, these define a map $(\pi,f)\colon U\to E\times\mathbb G_m$ on a suitable open subset $U\subset C$. The integrality conditions on the relevant points $P\in E(K)$ allow us to control the rank of the subgroup of $F^\times$ generated by the values $f(Q)$ at suitable lifts $Q\in U$ satisfying $\pi(Q)=P$, where $F/K$ is a finite extension of uniformly bounded degree.
For certain families of elliptic curves, this approach establishes
Lang's conjecture. We exhibit examples of such families for which
uniform boundedness of the Szpiro ratio is equivalent to a weak
$abc$-type statement for specific sequences of integer pairs.

In particular, we prove the following result:

\begin{mainthm}(Theorem \ref{thm:relative})
There exists a constant $c_5>1$ such that, for every
$\alpha,t\in\OO_K$ satisfying $\alpha t(\alpha-t)\neq 0$,
the elliptic curve $E_{\alpha,t}: y^2=x(x-\alpha)(x-t)$ satisfies:
\begin{equation*}
 \# \left\{P\in E_{\alpha,t}(K)\setminus\{O\} \; \bigg| \; \frac{x(P)}{\alpha}\in\OO_{K, S} \right\}
 \leq 2^{r+2}c_5^{r+4s}
\end{equation*}
where $r = \rk_{\Z}(E_{\alpha, t}(K))$.
In particular, Lang's conjecture \ref{intro:LangConjectureIntegral} holds for the Legendre family of elliptic curves.
\end{mainthm}

Moreover, we establish Lang's conjecture \ref{intro:LangConjectureIntegral} for several families of elliptic curves and provide examples of such families for which the boundedness of the Szpiro ratio is equivalent to a weak form of the \(abc\)-conjecture for certain sequences of integer triples:
\begin{itemize}
    \item some families with a non-trivial $K$-rational point of order $2$, including families of quadratic twists subject to certain local quadratic residue conditions (see Theorem \ref{th:twists} and Example \ref{ex:two}),
    \item some families with a non-trivial $K$-rational point of order $2$ and satisfying certain conditions on the valuations of the roots of the Weierstrass cubic (see Theorem \ref{thm:root} and Example \ref{prop:consecutive-abc}),
    \item some families admitting a cyclic subgroup of order $3$ defined over $K$, subject to certain conditions at places of split multiplicative reduction (see Theorem \ref{thm:three} and Example \ref{thm:three}).
\end{itemize}

\subsection{Organization of the paper}
In Section \ref{sec:generalBound}, we apply the uniform Mordell-Lang theorem for semiabelian varities of Han-Luo-Yu (\cite{HLY}) to bound the number of integral points on elliptic cuves in a general setting. The resulting bound involves an additional parameter, namely the rank of the subgroup generated by the valuation vectors of the multiplicative coordinates. In Section~\ref{sec:local}, we establish a local criterion for a rational function $g$ on an elliptic curve $E$, with divisor supported on a subgroup of $E[n]$, which allows us to control the valuations of $g(Q)$ for points $Q\in E(K_v)$ satisfying $[n]Q=P$ for an integral point $P\in E(K)$ and lying in the same coset modulo the subgroup of points with nonsingular reduction. In Section \ref{sec:examples}, we apply the local lemma established in Section \ref{sec:local} to prove Lang's conjecture for several families of elliptic curves. For some of these families, uniform boundedness of the Szpiro ratio is equivalent to a weak $abc$-type statement for specific sequences of integer pairs.

\subsection*{Acknowledgement}
\addtocontents{toc}{\protect\setcounter{tocdepth}{1}}
I would like to thank Marc Hindry for his valuable comments and suggestions throughout the development of this work, which helped me refine the arguments and develop the results further. I am also grateful to Joseph Silverman and Gaël Rémond for their helpful comments.
\addtocontents{toc}{\protect\setcounter{tocdepth}{2}}

\section{A general bound for the number of integral points on elliptic curves}
\label{sec:generalBound}

The aim of this section is to state and prove the Proposition \ref{prop:main}.

\begin{notation}
    \begin{itemize}
        \item $K$ is a number field, and $M_K$ is the set of places of $K$. We denote by $M_K^0$ (resp. $M_K^\infty$) the non-archimedean (resp. archimedean) places of $K$,
        \item $S \subset M_K$ is a finite subset which contains all the archimedean places. We set $s = \#S$.
        \item For a finite extension $F/K$, write $S_F$ for the places of $F$ above $S$.
        \item On $B\times\Gm$, where $B$ is an elliptic curve, we use
the compactification $B\times\PP^1$ and the line bundle:
    \[
     \mathcal{L} := \operatorname{pr}_B^*\OO_B(O_B)\otimes \operatorname{pr}_{\PP^1}^*\OO_{\PP^1}(2)
    \]
    \end{itemize}    
\end{notation}

For a specified integral Weierstrass equation defining $E$, one can consider the associated projective model $\mathcal{E} \longrightarrow \spec(\OO_{K, S})$ of $E/K$. Then, $E(\OO_{K,S})$
denotes the set of section $\left(\mathcal{E} \setminus O_\mathcal{E} \right)(\OO_{K,S})$. 
If $E/K$ is given by an integral Weierstrass equation: 
\[
E:\qquad y^2+a_2xy+a_3y =x^3 + a_2x^2+a_4x+a_6, \qquad a_1, a_2, a_3, a_4, a_6 \in \OO_{K}
\]
then, we recover the classical notion of $S$-integral points:
$$ E(\mathcal{O}_{K, S}) = \{ (x, y) \in \OO_{K, S} \; | \; y^2+a_2xy+a_3y =x^3 + a_2x^2+a_4x+a_6 \} $$

We use the following consequence of Theorem 1.1 of Han-Luo-Yu (\cite{HLY}) on the uniform Mordell-Lang conjecture for semiabelian varieties (UMLsa):

\begin{theorem}
    \label{th:HLY}
    Let $G$ be a semi-abelian variety over $\overline{\Q}$, equipped with the compactification $\overline G$ and line bundles $L,M$ as in Theorem 1.1 of \cite{HLY}. Let $X\subset G$ be a closed subvariety and set $d=\deg_{L+M}(\overline X)$.
    If $\Gamma \subset G(\overline{\Q})$ is a subgroup of finite rank, then $X(\overline{\Q})\cap\Gamma$ is covered by at most $c(\dim G,d)^{1+\rk\Gamma}$ cosets of algebraic subgroups contained in $X$, where $c(\dim G,d) > 0$ is a constant depending only on $\dim G$ and $d$.  In particular, if $X$ contains no positive-dimensional coset, then:
    \begin{equation}\label{eq:UML}
    \#\bigl(X(\overline{\Q})\cap\Gamma\bigr)
    \le c(\dim G,d)^{1+\rk\Gamma}
    \end{equation}
\end{theorem}

We consider:
        \begin{align*}
            \nu_{F,S}: F^\times &\longrightarrow \bigoplus_{w\notin S_F}\Z \\
            a &\longmapsto (w(a))_{w\notin S_F}
        \end{align*}
Only finite places occur in this direct sum, and their valuations
are normalized to have value group $\Z$. Ranks of valuation groups
mean ranks over $\Z$, equivalently dimensions after tensoring with
$\Q$. 

\begin{lemma}
\label{lem:graph}
Let $C/\bK$ be a smooth projective connected curve,
$\rho:C\longrightarrow B$ a nonconstant morphism to an elliptic curve, and
$f\in\bK(C)^\times$ a nonconstant function. Set
$a=\deg\rho$ and $b=\deg f$. The image:
\[
 X=(\rho,f)\bigl(C\setminus\operatorname{supp}(\divi f)\bigr)
                  \subset B\times\Gm
\]
is a closed irreducible curve of degree at most $a+2b$ and contains
no positive-dimensional algebraic subgroup coset. Consequently,
for every finite-rank subgroup $\Gamma\subset(B\times\Gm)(\bK)$:
\[
 \#(X\cap\Gamma)\leq c_{a+2b}^{1+\rk\Gamma}
\]
The same assertions hold after translation in $B\times\Gm$.
\end{lemma}

\begin{proof}
The morphism $(\rho,f):C\longrightarrow B\times\PP^1$ has closed image,
and intersecting that image with $B\times\Gm$ gives exactly $X$.
If its generic degree onto its image is $e$, the pullback of the
$\mathcal{L}$ has degree $a+2b$, so $e\deg_{\mathcal{L}} X=a+2b$.

A positive-dimensional coset contained in the irreducible curve
$X$ would equal $X$. Moreover, every connected one-dimensional algebraic subgroup of $B\times\Gm$ is either an elliptic curve or a one-dimensional torus. Since an elliptic curve is proper, every morphism from an elliptic curve to $\Gm$ is constant. Similarly, every homomorphism $\Gm\to B$ extends to a morphism $\PP^1\to B$, which is necessarily constant by the Riemann–Hurwitz formula. Thus a subgroup coset cannot have both projections nonconstant, whereas $X$ does. Therefore, applying Theorem \ref{th:HLY} yield the result.
Since translations preserve the degrees of the two projections and the
absence of positive-dimensional cosets, the last assertion follows.
\end{proof}

\begin{lemma}
\label{lem:rank}
Let $J$ be a finite set with a distinguished element $0 \in J$. Let:
\begin{align*}
    J &\longrightarrow E(K) \times F^\times \\
    j &\longmapsto (P_i, a_i)
\end{align*}
be a map. Assume $a_0=1$ and put:
\[
 H=\langle(P_i-P_0,a_i):i\in J\rangle\subset E(K)\times F^\times
\]
and $r = \rk_{\Z}(E(K))$.
We define:
\begin{align*}
 \tau&=\rk\langle\nu_{F,S}(a_i):i\in J\rangle \\
 \mathcal R&=\{(n_i)\in\Z^J:\ \textstyle\sum_i n_i(P_i-P_0)=O\} \\
 \sigma&=\rk\left\langle
  \nu_{F,S}\left(\prod_i a_i^{n_i}\right):(n_i)\in\mathcal R \right\rangle
\end{align*}
Then:
\begin{gather}
 0\leq\sigma\leq\tau\leq\sigma+r \label{eq:sigmatau}\\
 \rk H\leq r+|S_F|-1+\sigma \label{eq:jointrank}\\
 \rk\langle a_i:i\in J\rangle\leq |S_F|-1+\tau
 \label{eq:torusrank}
\end{gather}
Moreover, for every integer $n\geq2$, the number of classes represented by the $a_i$ in $F^\times/F^{\times n}$ is at most $n^{|S_F|+\tau}$.
\end{lemma}

\begin{proof}
The kernel of $\nu_{F,S}$ is $\OO_{F,S_F}^\times$, which is of rank
$|S_F|-1$ by Dirichlet's theorem. Applying this to the group
generated by the $a_i$ proves \eqref{eq:torusrank}.
Moreover, one has that the kernel of the first projection $p_1 : H \longrightarrow E(K)$ is given by $\ker(p_1) = \left\{\left(O,\prod_{i\in J}a_i^{n_i}\right) :(n_i)_{i\in J}\in\mathcal R \right\}$. Its valuation image has rank $\sigma$, so its
rank is at most $|S_F|-1+\sigma$. The image in $E(K)$ has rank
at most $r$, proving \eqref{eq:jointrank}.

Finally, one may define a surjective morphism $ \langle P_i-P_0, \;i \in J \rangle \longrightarrow \frac{\langle \nu_{F,S}(a_i):i\in J\rangle}{\left \langle\nu_{F,S}\left(\prod_i a_i^{n_i}\right):(n_i)\in\mathcal R \right\rangle}$. Thus, the rank of the quotient group on the left is at most $r$.
This proves \eqref{eq:sigmatau}.

Finally $A=\langle a_i\rangle$ is finitely generated, and its
torsion subgroup is cyclic because it is a subgroup of the roots
of unity of $F$. Hence $\#(A/A^n)\leq n^{\rk A+1}$.
Its image in $F^\times/F^{\times n}$ contains all the desired
classes, and the inequality \eqref{eq:torusrank} proves the last statement.
\end{proof}

\begin{proposition}
\label{prop:main}
Let $E/K$ be an elliptic curve of rank $r$. Let $C/\bK$ be a
smooth projective connected curve and suppose that a finite map
$\pi:C\longrightarrow E$ factors as:
\[
\begin{tikzcd}
    C \arrow[r, "\pi"] \arrow[d, "\rho"] & E \\
    B \arrow[ur, "{\eta(\,\cdot\,)+A}"']
\end{tikzcd}
\]
where $B/\bK$ is an elliptic curve, $\rho:C \longrightarrow B$ has degree
$a\geq1$, $\eta:B\longrightarrow E$ is an isogeny, and $A\in E(\bK)$.
Let $f\in\bK(C)^\times$ have degree $b\geq1$.
Let $\mathcal I\subset E(K)$ be a finite nonempty set, and assume that for every $P\in\mathcal I$, there exists $Q_P\in C(\overline K)$ such that $\pi(Q_P)=P$ and $f(Q_P)\neq 0,\infty$. Fix $P_0\in\I$ and set:
\[
 u_P=\frac{f(Q_P)}{f(Q_{P_0})},\qquad D=a+2b
\]
The following bounds hold.
\begin{enumerate}[label=(\roman*)]
\item If the $u_P$ belong to a multiplicative group of rank at
most $t$, then;
\begin{equation}\label{eq:mainfinite}
 \#\I\leq c_D^{1+r+t}
\end{equation}
for a constant $c_D > 0$ depending only on $D$.
\item Suppose there are a finite extension $F/K$ and an integer $h\geq1$ such that $a_P=u_P^h\in F^\times$ for every
$P$. Let $\tau$ and $\sigma$ be the valuation ranks of
Lemma \ref{lem:rank}, for $H = \big\langle (P,a_P), \; P \in I \big\rangle$. Then:
\begin{equation}\label{eq:mainval}
 \#\I\leq c_D^{r+|S_F|+\sigma}
       \leq c_D^{r+[F:K]s+\tau}
\end{equation}
for a constant $c_D > 0$ depending only on $D$.
In particular, if all $a_P$ are $S_F$-units, then there exists a constant $c_D > 0$, only depending on $D$, such that:
\begin{equation}\label{eq:mainunit}
 \#\I\leq c_D^{r+[F:K]s}
\end{equation}
\end{enumerate}
For an arbitrary finite map $\pi:C\longrightarrow E$, one can take
$B=E$, $\rho=\pi$, $\eta=\mathrm{id}$ and $A=O$.
\end{proposition}

\begin{proof}
Translate the curve in Lemma \ref{lem:graph} so that we consider the curve $\big\{ (\rho(Q_P)-\rho(Q_{P_0}),u_P) \; |\; P \in I \big\}$, and the associated subgroup $\Gamma = \big\langle (\rho(Q_P)-\rho(Q_{P_0}),u_P), \; P \in I \big\rangle \subseteq B(\overline{K}) \times \mathbb{G}_m(\overline{K})$. Since $\eta$ is an isogeny of elliptic curves, one has $\rk_{\Z} \big\langle \rho(Q_P)- \rho(Q_0), \; P \in I \big\rangle = \rk_{\Z} \langle P-P_0, \; P \in I \rangle = r$.
In case (i), this gives $\rk\Gamma\leq r+t$.

In case (ii), the homomorphism $\eta\times[h]$ maps $\Gamma$
onto the group generated by $(P-P_0,a_P)$. Its kernel is finite,
being contained in $\ker\eta\times\mu_h$, where $\mu_h$ is the subgroup of $F^\times$ which consists of $h$-th root of unity. The two groups
therefore have equal rank, and Lemma \ref{lem:rank} gives:
\[
 \rk\Gamma\leq r+|S_F|-1+\sigma
\]
Since $\pi$ factors through $\rho$, distinct $P$ give distinct selected pairs $(\rho(Q_P)-\rho(Q_{P_0}),u_P)$. Applying Lemma \ref{lem:graph}, and using $|S_F|\leq[F:K]|S|$ and $\sigma\leq\tau$ give the result.
\end{proof}

\section{A local comparison for division points}
\label{sec:local}

For $v \in M_K^0$, we denote by $K_v$ the associated complete local field, by $\OO_v$ the valuation ring associated to $v$, and by $\kappa_v$ its residue field. We write $E_0(K_v)$ for the subgroup of points with nonsingular reduction on a minimal Weierstrass equation. We refer to \cite{AEC} for the formal group and Tate curve formulas of elliptic curves, used below.

\begin{lemma}\label{lem:local}
Let $v \in M_K^0$ with associated complete local field $K_v$.
Fix an algebraic closure $\overline{K_v}$ and extend $v$ to
$\overline{K_v}$, keeping its original normalization.

Let $E/K_v$ be an elliptic curve given by a minimal integral
Weierstrass equation
\begin{equation}\label{eq:local-original}
  y^2+a_1xy+a_3y=x^3+a_2x^2+a_4x+a_6,
  \qquad a_i\in \OO_v
\end{equation}
Let $n\geq 2$ be an integer, and let $g\in\overline{K_v}(E)^\times$ satisfy $ \operatorname{supp}(\operatorname{div}(g)) \subseteq E[n](\overline{K_v})$. 
Suppose that $Q,Q'\in E(\overline{K_v})$ satisfy:
\begin{enumerate}
  \item $[n]Q$ and $[n]Q'$ are affine integral, i.e they are distinct from $O$ and have integral coordinates with respect to \eqref{eq:local-original},
  \item $Q'-Q\in E_0(K_v)$.
\end{enumerate}
Then $g(Q)$ and $g(Q')$ are defined and nonzero, and $v(g(Q'))=v(g(Q))$.
\end{lemma}

\begin{proof}
Write $D=Q'-Q$. The assertion is immediate if $D=O$, so assume $D\neq O$.

Choose a finite extension $L/K_v$ over which $Q$, $Q'$, $g$,
and all points of $E[n](\overline{K_v})$ are defined.
Let $R_L$ be its valuation ring, $\mathfrak m_L$ its maximal
ideal, and $\pi_L$ a uniformizer.
Throughout the proof, the valuation on $L$ is the extension
of $v$, without renormalization.

For an integral Weierstrass equation, even if it is not minimal,
the points reducing to $O$, together with $O$, form the subgroup
described by its formal group.
Every nonzero point in this subgroup has nonintegral affine
coordinates. Conversely, every nonintegral affine point reduces
to $O$. These facts follow from the formal-group construction for
an integral Weierstrass equation (see
\cite[Chapter~IV, \S\S1-2]{AEC}).

Fix $T\in E[n](L)$.
The point $Q-T$ cannot equal $O$, since otherwise $[n]Q=O$,
contrary to affine integrality.
If $Q-T$ were nonintegral on the original equation, it would
belong to its formal subgroup.
Since this subgroup is stable under multiplication by every
integer, we would obtain $[n](Q-T)=[n]Q$ in the same formal subgroup, again contradicting affine integrality.
Consequently, $Q-T$ and $Q'-T$ are affine integral on \eqref{eq:local-original} for every $T\in E[n](L)$.
In particular, neither $Q$ nor $Q'$ lies in $E[n](L)$.
Hence both points avoid the support of $\operatorname{div}(g)$,
so $g(Q)$ and $g(Q')$ are defined and nonzero.

Choose a minimal integral Weierstrass equation for $E/L$,
with coordinates $\widetilde{x},\widetilde{y}$.
The change of coordinates from this equation to
\eqref{eq:local-original} has the form:
\begin{equation}\label{eq:local-change}
  x=u^2\widetilde{x}+r,
  \qquad
  y=u^3\widetilde{y}+u^2s\widetilde{x}+t
\end{equation}
where $u\in R_L\setminus\{0\}$, $r, s, t \in R_L$.
The integrality of these parameters follows from
\cite[Chapter~VII, Proposition~1.3(d)]{AEC}.
Put $b=v(u)\geq 0$.

In the rest of the proof, $E_0(L)$ and $E_1(L)$ refer to this
minimal equation over $L$.
For $Z\in E(L)\setminus\{O\}$, define
\[
  d(Z)=
  \begin{cases}
    v\bigl(-\widetilde{x}(Z)/\widetilde{y}(Z)\bigr)
       & \text{if } Z\in E_1(L) \\[2mm]
    0 & \text{if } Z\notin E_1(L)
  \end{cases}
\]
Thus $d(Z)>0$ precisely when $Z$ is a nonzero formal point.
For such a point, $v(\widetilde{x}(Z))=-2d(Z)$.

If $Z$ is affine integral on the original equation and formal
on the new equation, then $x(Z)-r=u^2\widetilde{x}(Z)$, 
and therefore $0\leq v(x(Z)-r)=2b-2d(Z)$.
Since $Q-T$ and $Q'-T$ are affine integral on \eqref{eq:local-original} for every $T\in E[n](L)$, it gives:
\begin{equation}\label{eq:local-depth-bound}
  0 \leq d(Q-T)\leq b, \qquad \qquad  
  0 \leq d(Q'-T)\leq b
\end{equation}

Let $\mathcal N/R_L$ be the Néron model of $E/L$.
Its special fibre is smooth and reduced. By the Néron mapping property, $E(L)=\mathcal N(R_L)$. Hence, for $P\in E(L)$, write $\overline P:\operatorname{Spec}R_L\longrightarrow\mathcal N$ for the corresponding section, and by $C(P)$ the component of the special fibre met by this section.

By \cite[Proposition 3]{BuschMueller}, one find that:
\begin{equation}\label{eq:local-intersection-formula}
  v(g(P)) = c_{C(P)}+ \sum_T e_Td(P-T)
\end{equation}
where $c_{C(P)}$ is a constant only depending on the component $C(P)$.

\begin{itemize}
    \item if $b = 0$ : the change of coordinates
\eqref{eq:local-change} is integral with integral inverse. It therefore identifies the original Weierstrass model over $R_L$ with the chosen minimal model.
Since $D\in E_0(K_v)$, its reduction on the original model is nonsingular, and remains so after extending the residue
field. Hence $D\in E_0(L)$. It follows that $Q$ and $Q'=Q+D$ meet the same component of the Néron special fibre.

Moreover, \eqref{eq:local-depth-bound} gives $d(Q-T)=d(Q'-T)=0$ for all $T\in E[n](L)$. The desired equality now follows from \eqref{eq:local-intersection-formula}.

    \item if $b > 0$: We first show that $D$ is formal on the new equation and satisfies $d(D)\geq b$.
    
    Introduce the intermediate coordinates:
    \[
      X=x-r, \qquad Y=y-s(x-r)-t
    \]
    This is an integral change of coordinates with integral inverse, and:
    \[
      X=u^2\widetilde x, \qquad Y=u^3\widetilde y
    \]
If $\widetilde a_i$ are the coefficients of the minimal
equation over $L$, its equation in $X,Y$ is given by:
\[
  Y^2+u\widetilde a_1XY+u^3\widetilde a_3Y
  = X^3+u^2\widetilde a_2X^2 +u^4\widetilde a_4X +u^6\widetilde a_6
\]
Since $b>0$, its reduction is $Y^2=X^3$. This cubic has a unique singular point, namely $(0,0)$.
Furthermore, every smooth affine point on it has nonzero $X$-coordinate.

There are two possibilities for $D\in E_0(K_v)\setminus\{O\}$.
If $D$ reduces to $O$ on the original equation, then
$v(x(D))<0$. Since $r$ is integral, we get $v(x(D)-r)=v(x(D))<0$.
Otherwise, $D$ has smooth affine reduction.
The intermediate integral change of coordinates preserves
smoothness, so the preceding description of $Y^2=X^3$
implies that $v(x(D)-r)=v(X(D))=0$.
In either case:
\[
  v(\widetilde x(D)) = v(x(D)-r)-2b \leq -2b<0
\]
Thus $D\in E_1(L)$, and, using formal expansion, one has $d(D) = -\frac{1}{2} v(\widetilde x(D)) = b-\frac12v(x(D)-r) \geq b$, as claimed.

Fix $T\in E[n](L)$ and put $Z=Q-T$, $Z'=Q'-T=Z+D$. Both points are nonzero, and, by \eqref{eq:local-depth-bound}, $d(Z)\leq b$, $d(Z') \leq b$.

If $Z\notin E_1(L)$, then $Z'\notin E_1(L)$, since
$D\in E_1(L)$ and $E_1(L)$ is a subgroup.
Hence $d(Z)=d(Z')=0$.

Suppose now that $Z\in E_1(L)$. The formal group law has the form:
\[
  F(U,V)=U+V+\sum_{i,j\geq1} c_{ij}U^iV^j,
  \qquad \text{with }c_{ij}\in R_L
\]
In particular, for nonzero formal points $A,B$ with
$A+B\neq O$, one has $d(A+B)\geq\min\{d(A),d(B)\}$, with equality whenever $d(A)\neq d(B)$.
If $d(Z)<b$, then $d(Z)<d(D)$, so $d(Z')=d(Z)$. If $d(Z)=b$, the same inequality gives $d(Z')\geq b$. The upper bound $d(Z')\leq b$ then forces $d(Z')=b=d(Z)$. We have therefore proved $d(Q'-T)=d(Q-T)$ for every $T \in E[n](L)$.

Finally, $D\in E_1(L)\subseteq E_0(L)$, so $Q$ and $Q'$
meet the same component of the Néron special fibre.
Applying \eqref{eq:local-intersection-formula} to both points yields:
\[
  v(g(Q'))-v(g(Q)) = \sum_T e_T\bigl(d(Q'-T)-d(Q-T)\bigr) = 0
\]
\end{itemize}
This proves the lemma.
\end{proof}

\section{Applications of the previous results to Lang’s conjecture for some families of elliptic curves}
\label{sec:examples}

In this section, we give examples of families of elliptic curves for which Lang’s conjecture on integral points follows from the results of the previous sections.

In this section, $S \subseteq M_K$  is a finite subset containing all the archimedean places and all the places above $2$ and $3$. 

\subsection{Legendre family of elliptic curves}

For $\alpha, t \in \OO_{K}$ such that $\alpha t(t-\alpha) \neq 0$, we consider the elliptic curve given by the Weierstrass model:
$$E_{\alpha, t} : y^2=x(x-\alpha)(x-t)$$

Let $E/K$ be an elliptic curve given by a quasi-minimal Weierstrass model $y^2=x^3+Ax+B$, $A, B \in \OO_K$. We observe that, if $E[2](K) \neq \{ O \}$, then there exists $P \in E(\OO_{K}) \cap E[2](K) \setminus \{ O \}$, where a point in $E(\OO_{K})$ is identified with its generic fiber.
After an integral change of variables sending $P$ to $(0, 0)$, we obtain an integral model of $E/K$ of the form $E_{\alpha, t}$, for some $\alpha, t \in \OO_K$.

\begin{lemma}
\label{lem:rootfunction}
    Let $E_{\alpha, t} : y^2=x(x-\alpha)(x-t)$, with $\alpha, t \in \OO_K$ and $\alpha t(\alpha-t)\neq 0$. Put $T_0=(0,0)$, $T_\alpha=(\alpha,0)$, $T_t=(t,0)$. The function $f=\frac{x-t}{y}$ has degree two and divisor $\divi(f) = (O)+(T_t)-(T_0)-(T_\alpha)$. 

Moreover, let $v$ be a nonarchimedean valuation of residue characteristic different from $2$, extended to $\overline K$ without renormalization.
If $P, Q \in E(\overline{K})$ satisfy $[2]Q=P\neq O$, then $f(Q)$ is finite and nonzero, and:
\begin{equation}\label{eq:profile}
 \left|v(f(Q))+\frac{v(\alpha)}2\right| =\frac12\max\{0,v(\alpha) -v(x(P))\}
\end{equation}
Thus:
\begin{equation}\label{eq:constant}
 v(x(P))\ge v(\alpha)\quad\Longrightarrow\quad
 v(f(Q))=-\frac{v(\alpha)}2
\end{equation}
In particular, if $x(P) \in \OO_v$ and $\alpha \in \OO_v^\times$, then $f(Q) \in \OO_v^\times$.
\end{lemma}

\begin{proof}
One has $\divi(x-t)=2(T_t)-2(O)$ and $\divi(y) = (T_t)+(T_0)+(T_\alpha)-3(O)$. Subtracting the two divisors yields the first assertion of the lemma. 

Let  $v$ be a nonarchimedean valuation of residue characteristic different from $2$, extended to $\overline K$ without renormalization.
We write $Q=(X,Y)$, and we set:
\[
 U=\frac{X^2-\alpha t}{2Y},\qquad
 V=\frac{(X-\alpha)^2-\alpha(\alpha-t)}{2Y}
\]
Since $[2]Q\neq O$, one has $Q \notin E[2]$, and $U$, $V$ and $f(Q)$ are well-defined. Duplication and subtraction formulas give:
\begin{align*}
 &U^2=x(P), &&V^2=x(P)-\alpha \\
 &U-V=\alpha f(Q), &&U+V=f(Q)^{-1}
\end{align*}
Fix a choice $\sqrt \alpha \in \overline{K}$, and set $z=\sqrt \alpha\,f(Q)$. Then, from $2U = \alpha f(Q) + f(Q)^{-1}$, one deduce that $\frac{x(P)}\alpha=\frac{(z+z^{-1})^2}{4}$.
If $v(z)\neq 0$, then $v \left(\frac{x(P)}{\alpha} \right)=2 \min(v(z), -v(z)) = -2 |v(z)|$. If $v(z)=0$, then $\frac{(z+z^{-1})^2}{4} \in \OO_v$, and then $x(P) \geq v(\alpha)$, hence $v(z) = v \left( \frac{x(P)}{\alpha} \right)$.
\end{proof}

\begin{theorem}\label{thm:relative}
There exists a constant $c_5 > 0$ such that for every $\alpha,t\in \OO_K$ with $\alpha t(\alpha-t) \neq 0$, one has:
\begin{equation}\label{eq:relative}
 \# \left\{P\in E_{\alpha,t}(K)\setminus\{O\} \; \bigg| \; \frac{x(P)}{\alpha}\in\OO_{K, S} \right\}
 \leq 2^{r+2}c_5^{r+4s}
\end{equation}
where $r = \rk_{\Z}(E_{\alpha, t}(K))$.
In particular, for every $t\in \OO_K\setminus\{0,1\}$:
\begin{equation}\label{eq:legendre}
 \# E_{1, t}(\OO_{K, S}) \le2^{r+2}c_5^{r+4s}
 \leq C^{r+s+1}
\end{equation}
where $r = \rk_{\Z}(E_{1, t}(K))$ and with an absolute constant $C > 0$.
\end{theorem}

\begin{proof}
We set $I_{\alpha, t}(S) := \left\{P\in E_{\alpha,t}(K)\setminus\{O\} \; \bigg| \; \frac{x(P)}{a}\in\OO_{K, S} \right\}$.
We write $E_{\alpha,t}(K) = \bigcup_{j \in J} E_j$, where $E_j$ runs over the classes of $E_{\alpha,t}(K)$ modulo $2m_M E_{\alpha,t}(K)$, and $|J|=\left|E_{\alpha,t}(K)/2m_M E_{\alpha,t}(K)\right|\leq (2m_M)^{r+2}$.
Fix $j_0 \in J$ and $P_0 \in I_{\alpha, t}(S)$ a representant of its class. We choose $Q_0$ with $[2]Q_0=P_0$, and we set $F=K(Q_0)$. We have $[F:K]\leq 4$. Moreover, for each $P \in I_{\alpha, t}(S)$ with $P \equiv P_0 \pmod{2E_{\alpha,t}(K)}$, we choose $R_P\in E(K)$ with
$P-P_0=[2]R_P$, and we set:
\[
 Q_P=Q_0+R_P,\qquad
 u_P=\frac{f(Q_P)}{f(Q_0)}\in F^\times 
\]
At every finite $w\notin S_F$, since $v(x(P)), v(x(P_0)) \geq v(\alpha)$, Lemma \ref{lem:rootfunction} gives
$w(f(Q_P))=- \frac{w(\alpha)}{2}=w(f(Q_0))$. Hence $u_P\in \mathcal O_{F,S_F}^{\times}$.
Then, applying Proposition \ref{prop:main}, (ii), together with Dirichlet's unit theorem, with $\pi = [2]$, $f = \frac{x-t}{y}$ and $F = K(Q_0)$, we obtain:
$$\# \left(E_{j_0} \cap I_{\alpha, t}(S) \right) \leq c_5^{r+4s}$$
Using $|J| \leq 2^{r+2}$, it yields:
$$\# I_{\alpha, t}(S) \leq 2^{r+2} c_5^{r+4s} \leq C^{1+r+4s}$$
where $C > 0$ is a uniform constant.
\end{proof}

\subsection{\texorpdfstring{Some families with only one non-trivial $K$-rational $2$-torsion point}{Some families with only one non-trivial K-rational 2-torsion point}}

\begin{proposition}
\label{prop:index}
Assume that $S \subseteq M_K$ is a finite subset containing
all archimedean places and all places above two and three. Let $E/K$ be an elliptic curve given by the Weierstrass model:
\[
 E:\quad y^2=x^3+Ax^2+Bx,\qquad A,B\in\OKS
\]
and suppose that this model is minimal outside $S$. Set $r=\rk_{\Z} E(K)$ and $s=|S|$.
We define:
\[
 \mathcal D=\{v\notin S \; | \; v(A)=0,\ v(B)>0, \ \overline A\in\kappa_v^{\times2}\}
\]
where $\overline A$ denotes the reduction of $A$ modulo $v$, and:
\[
 \delta:E(K)\longrightarrow\prod_{v\in\mathcal D}E(K_v)/E_0(K_v),
 \qquad
 H=[12]E(K)\cap\ker\delta.
\]
Then:
\begin{equation}\label{eq:indexbound}
 \#E(\mathcal O_{K,S}) \leq [E(K):2H]c_5^{r+8s}
\end{equation}
\end{proposition}

\begin{proof}
Let $\alpha,\beta \in \overline{K}$ be the roots of $X^2+AX+B$, set $L=K(\alpha)$ and $f= \frac{x-\beta}{y}$ on $E_L$. We have $[L:K]=2$, and, denoting $S_L$ the places of $L$ above $S$, one has $\alpha, \beta \in \OO_{L, S_L}$.
We write $E(K) = \bigcup_{j \in J} E_j$, where $E_j$ runs over the classes of $E(K)$ modulo $2H$, and $|J|=[E(K):2H]$. For $j_0 \in J$ such that $E(\OO_{K, S}) \cap E_j \neq \emptyset$, we choose a representant $P_0 \in E(\OO_{K, S})$ and $Q_0$ with $[2]Q_0=P_0$.
We set $F=L(Q_0)$. Since $\deg([2])=4$, $[F:K]\leq 8$.
For $P=P_0+[2]h_P$ with $h_P\in H$, we choose $Q_P=Q_0+h_P$.

Fix $v\notin S$ and a place $w$ of $L$ above $v$.
If $w(\alpha)=0$, Lemma \ref{lem:rootfunction} yields $w(f(Q_P)) = w(f(Q_0)) = 0$ at every place of $F$ above $w$, which we continue to denote by $w$.
Suppose $w(\alpha)>0$. 
\begin{itemize}
    \item If $w(\beta)>0$, then $v(A)>0$ and $v(B)>0$.
The reduced cubic is the cusp $y^2=x^3$, and since the equation is minimal, the reduction is additive. Thus, as $h_P \in [12]E(K)$ and since, in this case, $[12]E(K) \subseteq E_0(K_v)$, we obtain $h_P\in E_0(K_v)$.
    \item If $w(\beta)=0$, then $v(A)=0$ and $v(B)>0$. The invariants:
\[
 c_4=16(A^2-3B),\qquad \Delta=16B^2(A^2-4B)
\]
give multiplicative reduction of type $I_{2v(B)}$. Moreover, we compute that:
\begin{enumerate}
    \item if the reduction $\overline{A}$ of $A$ modulo $v$ verify $\overline{A} \in \kappa_v^{\times 2}$, where $\kappa_v$ is the residue field with respect of $v$, then $v$ is a place of split multiplicative reduction. In this case, $v\in\mathcal D$ and $h_P\in E_0(K_v)$ by definition of $H$.
    \item if $\overline{A} \neq \kappa_v^{\times 2}$, then $v$ is a place of non-split multiplicative reduction. Since, in this case, $[12]E(K_v) \subseteq E_0(K_v)$, we obtain $h_P \in E_0(K_v)$.
\end{enumerate}
\end{itemize}

In either case, it follows from Lemma \ref{lem:local} that $\frac{f(Q_P)}{f(Q_0)} \in \OO_{F,S_F}^{\times}$.
Then, we apply Proposition \ref{prop:main}, (ii), together with Dirichlet's unit theorem, to obtain:
$$\# \left(E_{j_0} \cap E(\OO_{K, S} \right) \leq c_5^{r+8s}$$
for an absolute constant $c_5 > 0$. Since $|J| \leq [E(K):2H]$, we finally obtain:
$$\#E(\OO_{K, S}) \leq [E(K):2H]c_5^{r+8s}$$
\end{proof}

\begin{theorem}
\label{th:twists}
Let $K$ be a number field, and let $S$ be a finite set of places containing all the archimedean places and the places above $2$ and $3$. Let $b,d\in\OKS$ satisfy, for all $v \notin S$:
\[
 bd(1-4b)\ne0,\qquad 1-4b\notin K^{\times2},\qquad
 v(d)\in\{0,1\}
\]
Moreover, suppose that at every $v\notin S$ with $v(d)=0$ and $v(b)>0$, the image of $-d$ is not a nonsquare in the residue field $\kappa_v$. We consider the family of elliptic curves:
\[
 E_{b,d}:\quad y^2=x^3-dx^2+d^2bx
\]
which are all quadratic twists of $E_{b, 1}$.
This equation is minimal outside $S$, and $E_{b,d}(K)[2]=\{O,(0,0)\}$. Denoting $r_{b, d} =\rk_{\Z} E_{b,d}(K)$ and $s=|S|$, the following inequality holds:
\begin{equation}\label{eq:twistbound}
 \#E_{b,d}(\OO_{K,S}) \leq (24c_5^8)^{r_{b, d}+s+1}
\end{equation}
\end{theorem}

\begin{proof}
The invariants $c_4$ and the discriminant $\Delta$ of the Weierstrass model defining $E_{b, d}$ are given by:
\[
 c_4=16d^2(1-3b),\qquad
 \Delta=16d^6b^2(1-4b)
\]
Fix $v\notin S$. 
\begin{itemize}
    \item If $v(d)=0$ and $v(b)>0$, then $c_4$ is a unit, hence
the equation is minimal with multiplicative reduction of type
$I_{2v(b)}$. Since $-d \notin \kappa_v^{\times 2}$, we check that $v$ is a place of nonsplit multiplicative reduction.
If $v(d)=v(b)=0$ and $v(1-4b)>0$, then $\overline{1-3b} = \overline{4} \in \kappa_v$, so $c_4$ is again a unit, the equation is minimal and the reduction is multiplicative.
If $v(d)=v(b)=v(1-4b)=0$, its discriminant is a unit.

    \item Suppose $v(d)=1$. If $v(b)>0$ or $v(1-4b)>0$, the element $1-3b$ is a unit, so $v(c_4)=2<4$. Otherwise $v(\Delta)=6<12$. Either inequality proves minimality, since a nonminimal integral equation has respectively $v(c_4)\geq 4$ and $v(\Delta)\geq 12$.
    The reduction is the cusp $y^2=x^3$ and hence is additive.
\end{itemize}
This proves minimality at every required place.

We compute that the discriminant of the quadratic factor $x^2-dx+d^2b$ equals $d^2(1-4b) \notin K^{2}$. Then, $E[2](K) = \{O, (0, 0)\}$.

We keep the notation of Proposition \ref{prop:index}, which we apply here with $A=-d$ and $B=d^2b$. Let $v \notin S$ a place with $v(A)=0$ and $v(B)>0$. Thus $v(d)=0$ and $v(b)>0$. Then, by hypothesis, we have  $\overline{A}=-\overline d \notin \kappa_v^{\times 2}$. Thus $\mathcal{D}$ is empty, and Proposition \ref{prop:index} yields the result.

\end{proof}

\begin{proposition}
\label{prop:existence}
Fix a positive integer $b$. There are infinitely many $d \in \N^\times$, coprime to $6b$, such that for every prime $p>3$ dividing $b$, one has $ \left(\frac{-d}{p}\right)=-1$. For each such $d$, the curve:
\[
 E_{b,d}:\quad y^2=x^3-dx^2+d^2bx
\]
has exactly one nonzero rational point of order two. For every finite subset $\{\infty \} \cup \{2\} \cup \{3\} \subseteq S \subseteq M_{\Q}$, and denoting $r_{b, d} =\rk_{\Z}(E_{b,d}(\mathbb Q))$, the following inequality holds:
\[
 \#E_{b,d}(\mathbb Z_S)\le24^{r_{b, d}+2}c_5^{r_{b, d}+8|S|}
\]
\end{proposition}

\begin{proof}
For each prime $p>3$ dividing $b$, choose $a_p\in\mathbb F_p^\times$
such that $-a_p$ is a nonsquare. The Chinese remainder theorem gives
a residue class $a$ modulo $M=6\prod_{\substack{p\mid b\\p>3}}p$ with $a\equiv1\pmod{6}$ and $a\equiv a_p\pmod p$ for all these
primes. This class is, by construction, coprime to $M$. Dirichlet's theorem gives infinitely many primes $d'\equiv a\pmod M$. These $d'$ are coprime to $6b$ and satisfy the prescribed nonsquare conditions. Moreover, it is well-known (see, for example, \cite{hooley}) that, for $X \in \N^*$:
\[
 \#\{0\leq k<X:d'+Mk\text{ is squarefree}\}
 = X\prod_{p\nmid M} \left(1-\frac{1}{p^2} \right)+O_{a,q} \left(\sqrt X \right)
\]
This give infinitely many positive integer $d$ which satisfy the conditions of the proposition. Since $b \in \N^\times$, $1-4b \notin \Q^{\times 2}$. Then, for every finite subset $\{\infty \} \cup \{2\} \cup \{3\} \subseteq S \subseteq M_{\Q}$, we apply Proposition \ref{th:twists} to obtain the result.
\end{proof}

\begin{example}
\label{ex:two}
Let $n\geq 1$ be an integer. Consider the elliptic curve $E_n$ given by the following integral Weierstrass model:
\[
 E_n: y^2=x^3-x^2+7^n x
\]
and set $r_n=\rk_{\Z} E_n(\Q)$.
This is a globally minimal integral Weierstrass equation, and
$E_n(\mathbb Q)[2]=\{O,(0,0)\}$. Moreover, there exists a constant $c_5\geq1$, independent of $n$, such that:
\[
 \#E_n(\OO_{K, S})\leq (24c_5^8)^{r_n+4+s}
\]

Denoting by $\Delta_n$ the minimal discriminant of $E_n$, by $N_n$ the conductor of $E_n$, and by $\sigma_n := \frac{\log|\Delta_n|}{\log N_n}$ the Szpiro ratio of $E_n$, one has:
\begin{equation}\label{eq:equivalence}
 \sup_{n\geq1}\sigma_n<\infty \iff \exists c,\delta>0\ \ \forall n\geq1 \quad \rad(4\cdot7^n-1)\geq c\,7^{\delta n}
\end{equation}
Thus, uniform boundedness of the Szpiro ratios in this family is equivalent to a weak form of the \(abc\) conjecture restricted to the triples $(1,4\cdot7^n-1,4\cdot7^n)$ and follows from the
$abc$ conjecture.
\end{example}

\begin{proof}
Put $b=7^n$ and $d=1$. Since $\left(\frac{-d}{7}\right)=\left(\frac{-1}{7}\right)=-1$, the hypothesis of Proposition \ref{prop:existence} are then satisfied, and it yields the following bound:
\[
 \#E_n(\OO_{K, S})\leq (24c_5^8)^{r_n+4+s}
\]
for an absolute constant $c_5 > 0$. 
Since $E_n[2](\Q)$ contains $(0, 0)$ and since the discriminant $1-4b$ of $x^2-x+b$ is negative, one has $E_n[2](\Q) = \{ O, (0, 0) \}$.

The invariants formulas of the Weierstrass equation defining $E_n$ are given by:
\[
 c_4=16(1-3b),\qquad \Delta_n=16b^2(1-4b)
\]
We check that for $p=7$, the invariant $c_4$ is a unit, and the reduction is non-split multiplicative of type $I_{2n}$. At an odd prime
$p\mid 4b-1$, one has $b\equiv 4^{-1}\pmod p$ and hence
$c_4 \equiv 4\pmod p$. Thus the equation is minimal and the reduction
is multiplicative at every such prime, including $p=3$.
At $p=2$ one has $v_2(\Delta)=4<12$, which implies the minimality at $p=2$. The exponent $f_2$ of the conductor $N_n$ of $E_n$ at $p=2$ can be read off from Tate's algorithm together with Ogg's formula, and we check that:
\begin{itemize}
    \item If $n$ is odd, the reduction has type $\mathrm{II}$, and $f_2=4$,
    \item if $n$ is even, the reduction has type $\mathrm{III}$, and $f_2=3$.
\end{itemize}
Write $q_n=4\cdot7^n-1$ and $R_n=\rad(q_n)$. The preceding
discussion yields:
\[
 \sigma_n= \frac{\log16+2n\log7+\log q_n}
 {f_n\log2+\log7+\log R_n} =\frac{3n\log7+O(1)}{\log R_n+O(1)}
\]
with constants independent of $n$. To check the equivalence explicitly,
suppose first that $\sigma_n\leq M$ for all $n$, with $M>0$.
Since $q_n\geq3\cdot7^n$ and $N_n\leq112R_n$, one obtains:
\[
 48\cdot7^{3n}\leq|\Delta_n|\leq N_n^M\leq(112R_n)^M,
 \qquad
 R_n\geq\frac{48^{1/M}}{112}\,7^{3n/M}
\]
Conversely, suppose $R_n\geq c\,7^{\delta n}$ with fixed
$c,\delta>0$. Since $N_n\geq56R_n$, one has:
\[
 |\Delta_n|\leq64\cdot7^{3n}
 \leq64c^{-3/\delta}R_n^{3/\delta}
 \leq64(56c)^{-3/\delta}N_n^{3/\delta}
\]
Taking logarithms shows that $\sigma_n$ is uniformly bounded.
This proves the equivalence \eqref{eq:equivalence}.
\end{proof}

\subsection{Families with bounded root or coefficient valuations} ~\\
In this and the next section, let $M\geq1$, and set $m_M=\lcm(12,1,2,\ldots,2M)$. In particular $m_1=12$.

\begin{theorem}
\label{thm:root}
Let the Weierstrass equation:
\[
 E:\ y^2=x^3+Ax^2+Bx,\qquad A,B\in\OO_{K,S},\quad B(A^2-4B)\neq 0
\]
be minimal outside $S$. Choose a root $\alpha$ of $X^2+AX+B$,
put $\beta=-A-\alpha$, and let $L=K(\alpha)$, so $[L:K]\leq2$.
Fix $M\geq1$ and assume that for every finite $w\notin S_L$, one has:
\begin{equation}\label{eq:activeroot}
 w(\beta)=0\quad\Longrightarrow\quad w(\alpha)\leq M
\end{equation}
Then:
\begin{equation}\label{eq:rootbound}
 \#E(\OO_{K,S})\leq(2m_M)^{r+2}c_5^{r+8s} \leq(2m_Mc_5^8)^{r+s+1}
\end{equation}
In particular the conclusion holds if $0\leq w(\alpha)\leq M$
for every $w\notin S_L$. 
\end{theorem}

\begin{proof}
There are at most $(2m_M)^{r+2}$ classes of $E(K)/2m_ME(K)$. Fix such a class together with a representant $P_0$. Choose $Q_0$ with $[2]Q_0=P_0$, and set $F=L(Q_0)$. One has $[F:K] \leq 8$.
For all $P \in E(\OKS)$ such that $P=P_0+[2m_M]R_P$, we take:
\[
 Q_P=Q_0+m_MR_P,\qquad a_P=\frac{f(Q_P)}{f(Q_0)},\qquad f=\frac{x-\beta}{y}
\]
All these points belong to $E(F)$ and satisfy $[2]Q_P=P$.
The values of $f$ are nonzero and finite, because its support
is $E[2]$ and, since, for any $v \notin S$, the reduction of $P$ mod $v$ doesn't meet $O$, one has $Q_P \notin E[2]$.

Let $w$ be a place of $L$ above $v\notin S$. The roots
$\alpha,\beta$ are integral, being roots of a monic integral
polynomial. If $w(\alpha)=0$, Lemma \ref{lem:rootfunction} makes
both values units at every extension of $w$.

Suppose $w(\alpha)>0$. Then $v(B)>0$. If $v(A)=0$, the
polynomial $X^2+AX+B$ has two distinct roots modulo $v$,
and hence splits over $K_v$ by Hensel's lemma. Consequently $L_w=K_v$,
and the root valuations are $v(B)$ and zero. Since the root $\alpha$
has $v(\alpha) > 0$, and $v(\beta) = v(-A-\alpha) = 0$, \eqref{eq:activeroot} gives
$1\leq v(B)\leq M$. The invariant formulas:
\[
 c_4=16(A^2-3B),\qquad \Delta=16B^2(A^2-4B)
\]
show that the fibre is multiplicative of type $I_{2v(B)}$.
Its rational component group is killed by $m_M$.
If instead $v(A)>0$, the reduction of the minimal equation
is the cusp $y^2=x^3$, so it is additive and its component
group is killed by $12$, hence by $m_M$.

In either case, $Q_P-Q_0=[m_M]R_P\in E_0(K_v)$. Applying Lemma \ref{lem:local} with $n=2$, we obtain that every valuation of $a_P$ above $w$ is zero. We have therefore proved that $ a_P\in\OO_{F,S_F}^\times$.

We write $E(K) = \bigcup_{j \in J} E_j$, where $E_j$ runs over the classes of $E(K)$ modulo $2m_M E(K)$, and $|J|=\left|E(K)/2m_M E(K)\right|\leq (2m_M)^{r+2}$. Apply Proposition \ref{prop:main} with $C=B=E$, $\rho=\mathrm{id}$, $\eta=[2]$, translation $O$, the degree-two function $f$ and $I = E_j \cap E(\OKS)$.
Here $D=5$, $h=1$, $[F:K]\leq8$, and the normalized valuation
rank is zero. We find that $\# (E_j \cap E(\OKS)) \leq c_5^{r+8s}$.
Thus, $\#E(\OKS) \leq (2m_M)^{r+2}c_5^{r+8s}$. Since $s\geq1$, one has
$r+2\leq r+s+1$ and $r+8s\leq8(r+s+1)$, which proves the second inequality.
\end{proof}

\begin{corollary}
\label{cor:coefficient}
Fix $M\geq1$. Let:
\[
 E:\ y^2=x^3+Ax^2+Bx, \qquad A,B\in\OO_{K,S},\quad B(A^2-4B)\neq 0
\]
be minimal outside $S$, and suppose that $0\leq v(B)\leq M$ for all $v \notin S$.
Then:
$$\#E(\OO_{K,S}) \leq(2m_Mc_5^8)^{r+s+1}$$
\end{corollary}

\begin{proof}
Use notation of Theorem \ref{thm:root}. At a place $w\notin S_L$
with $w(\beta)=0$, if $w(\alpha)=0$ there is nothing to check.
Otherwise $A=-(\alpha+\beta)$ is a unit at the underlying
place $v$, and $B$ is nonunit. By Hensel's lemma, as in the preceding proof, we obtain $L_w=K_v$ and $w(\alpha)=v(B)\leq M$.
Thus, \eqref{eq:activeroot} holds at every $w$, and
Theorem \ref{thm:root} applies with the same $M$.
\end{proof}

\begin{corollary}
\label{cor:Mone}
We keep the notation of Corollary \ref{cor:coefficient}. Assume that $S_L$ contains the place above $2$, and that one chosen root $\alpha$ satisfies $w(\alpha)\in\{0,1\}$, for every $w\notin S_L$.
Then:
\begin{equation}\label{eq:Monebound}
 \#E(\OO_{K,S}) \leq(24c_5^8)^{r+s+1}
\end{equation}
In particular, this holds if $v(B)\in\{0,1\}$ for every $v\notin S$.
\end{corollary}

\begin{proof}
Fix a place $w\notin S_L$, and consider the given Weierstrass
equation over $L_w$, whose two-division points have abscissae
$0,\alpha,\beta$.
Suppose, for a contradiction, that this equation is not minimal.
A change of variables to a minimal integral equation then has
the form:
\[
  x=u^2x'+r_0,\qquad
  y=u^3y'+u^2s_0x'+t_0
\]
with $w(u)\geq1$.

Let $T_0$ and $T_\alpha$ be the nonzero two-torsion points
with $x(T_0) = 0$ and $x(T_\alpha) = \alpha$.
Write the new integral Weierstrass equation as:
\[
  y'^2+a_1'x'y'+a_3'y' =x'^3+a_2'x'^2+a_4'x'+a_6',\qquad a_i'\in\mathcal O_{L_w}
\]
Since $2\in\mathcal O_{L_w}^\times$, completing the square
with $Y'=y'+\frac{a_1'x'+a_3'}{2}$ gives $Y'^2=f(x')$, where $f(X)=X^3+\left(a_2'+\frac{a_1'^2}{4}\right)X^2 +\left(a_4'+\frac{a_1'a_3'}{2}\right)X +a_6'+\frac{a_3'^2}{4} \in\mathcal O_{L_w}[X]$.
In these coordinates, $[-1]$ is given by $(x',Y')\mapsto(x',-Y')$.
Thus every nonzero two-torsion point has $Y'=0$, and its
abscissa is a root of the monic polynomial $f$.
In particular, $x'(T_0), x'(T_\alpha) \in \mathcal O_{L_w}$.
Consequently, since one has:
\[
  \alpha
  =x(T_\alpha)-x(T_0)
  =u^2\bigl(x'(T_\alpha)-x'(T_0)\bigr)
\]
we obtain $w(\alpha) = 2w(u)+w\bigl(x'(T_\alpha)-x'(T_0)\bigr) \geq 2$.
This contradicts the assumption $w(\alpha)\in\{0,1\}$.
Thus the given equation is minimal over $L_w$.
It is therefore also minimal over $K_v$, where $v$ is the
restriction of $w$ to $K$.
Applying Corollary \ref{cor:coefficient} with $M=1$, this yields the first part of the corollary. The last assertion follows from the fact that, if $v(B) \in \{0, 1 \}$ for every $v \notin S$, then, there is one root $\alpha$ such that $w(\alpha) \in \{0, 1 \}$ for every $w \notin S_L$. Indeed, fix $v\notin S$. If $v(B)=0$, both roots $\alpha$ and $\beta$ are $v$-units. If $v(B)=1$ and $v(A)=0$, the polynomial
splits locally with root valuations zero and one. If $v(B)=1$
and $v(A)>0$, both roots have $K_v$-normalized valuation
$\frac{1}{2}$. The quadratic extension $K_v(\alpha)/K_v$ is ramified of index two, so their valuations normalized on $L_w$ are both equal to one. This concludes the proof of the corollary.
\end{proof}

\begin{example}\label{prop:consecutive-abc}
For every integer $n \geq 1$, consider the elliptic curve given by the following integral Weierstrass model:
\[
 E_n\quad y^2=x^3+(4n+2)x^2+x
\]
The Weierstrass model is globally minimal, and $E_n(\Q)[2]=\{O,(0,0)\}$.

Moreover, there exists an absolute constant \(c_5\ge2\) such that, for every finite subset $S \subseteq M_{\Q}$ containing $\{\infty,2,3\}$, with $s=|S|$, denoting \(r_n=\rk_{\Z} E_n(\Q)\), the following inequality holds:
\[
 \#\mathcal E_n(\OO_{\Q,S}) \leq (24c_5^8)^{r_n+s+1}.
\]

Finally, denoting \(R_n=\rad(n(n+1))\) the radical of $n(n+1)$, $N(E_n)$ the conductor of $E_n$ and $\sigma(E_n) := \frac{\log|\Delta_{\min}(E_n)|}{\log N(E_n)}$ the Szpiro ratio $\sigma(E_n)$ of $E_n$, the following assertions are equivalent:
\begin{enumerate}[label=(\roman*)]
\item There exists an absolute constant \(B>0\) such that
\(\sigma(E_n)\le B\) for all \(n\ge1\).
\item There exist constants \(C_0,\kappa>0\) such that
\[
 \forall n \in \N^{\times} \quad n+1\le C_0\rad(n(n+1))^\kappa
\]
\end{enumerate}
Thus uniform boundedness of the Szpiro ratios in this family is equivalent
to a weak form of the \(abc\) conjecture restricted to the triples
\((1,n,n+1)\).
\end{example}

\begin{proof}
Besides the $\Q$-rational non-trivial $2$-torsion point $(0, 0)$, every non-trivial $2$-torsion point $P$ are those with $x(P)$ a roots of \(X^2+AX+1\), whose discriminant is $A^2-4=16n(n+1)$. The inequalities \(n^2<n(n+1)<(n+1)^2\) show that this discriminant is
not a rational square. Hence \(E_n(\Q)[2]=\{O,(0,0)\}\).

Write \(A=4n+2\). The invariants of the Weierstrass model defining $E_n$ are
\[
 c_4=16(A^2-3)=16(16n^2+16n+1),
 \qquad
 \Delta=16(A^2-4)=2^8n(n+1)
\]
For every odd prime \(p\mid n(n+1)\), one has \(c_4\equiv16\pmod p\).
The equation is therefore minimal with multiplicative reduction at
such a prime, and the conductor exponent is \(1\). At all remaining odd
primes the discriminant is a unit, so the reduction is good.

At \(p = 2\), one has \(v_2(c_4)=4\). After a change of variables to a minimal integral equation over \(\Q_2\), its discriminant is divided
by \(2^{12e_n}\), where \(e_n\ge0\) is an integer. The corresponding
\(c_4\)-invariant has valuation \(4-4e_n\ge0\). Consequently
\(e_n\in\{0,1\}\). Writing \(f_n=v_2(N(E_n))\), the standard local
conductor bound gives \(0\leq f_n\leq 8\) (see Theorem 10.4 \cite{AEC2}[Chap. IV]). Since \(n(n+1)\) is even,
these observations prove the first part of the proposition. In particular:
\[
 \frac{n(n+1)}{16}
 \le |\Delta_{\min}(E_n)|\le256n(n+1), \qquad \frac{R_n}{2}\le N(E_n)\le128R_n
 \tag{6}
\]
Now, by Corollary \ref{cor:coefficient} applied with $B=1$ and $M=1$, one obtain that there exists an absolute constant $c_5 > 0$ such that for any finite subset $S \subseteq M_K$ containing $\{ \infty, 2, 3 \}$ with $s=|S|$, the following inequality holds:
$$\#E(\OO_{K,S}) \leq(24c_5^8)^{r+s+1}$$

We now prove the last part of the proposition. Suppose first that
\(\sigma(E_n)\leq B\) for every \(n\). Then (6) gives:
\[
 n(n+1)\le16|\Delta_{\min}(E_n)| \le16N(E_n)^B \leq 16(128R_n)^B
\]
Since \((n+1)^2\le2n(n+1)\) for \(n\ge1\), this proves that (i) implies (ii), with \(\kappa=B/2\) and a suitable \(C_0>0\).
Conversely, assume that there exist constants \(C_0,\kappa>0\) such that
\[
 \forall n \in \N^{\times} \quad n+1\le C_0\rad(n(n+1))^\kappa
\]
By (6), we obtain:
\[
 |\Delta_{\min}(E_n)| \leq 256(n+1)^2 \leq 256C_0^2R_n^{2\kappa} \leq 256C_0^2\,2^{2\kappa}N(E_n)^{2\kappa}
\]
After increasing \(C_0\) to be at least \(1\), and using \(N(E_n)\ge2\),
we obtain a uniform bound for \(\sigma(E_n)\). This proves the
equivalence.

\end{proof}

\subsection{\texorpdfstring{Examples of families without rational $2$-torsion}{Examples of families without rational 2-torsion}}

Let $n \geq 2$ be an integer. We briefly recall the notion of canonical subgroup $\mu_n$ in the Tate uniformization, for a place $v$ of split multiplicative reduction for an elliptic curve $E/K_v$. We refer to \cite[Chapter V, §§3–5]{AEC2} for the theory of Tate uniformization used here, and to \cite[Chapter IV]{AEC} for the theory of formal groups of elliptic curves. We also refer to \cite[Chapters 10 and 11]{LangFDG} for the general theory of Néron functions.

Let $v$ be a place of split multiplicative reduction for $E/K_v$, with Tate parameter $q\in K_v^\times$, $v(q)>0$, and Tate uniformization:
\[
\Phi_q : K_v^\times/q^{\mathbb Z} \;\xrightarrow{\ \sim\ }\; E(K_v)
\]
For $n\geq 1$, fixing $q^{1/n}\in\overline{K_v}$ gives:
\[
E[n](\overline{K_v}) \;\cong\; \mu_n(\overline{K_v}) \times \langle q^{1/n}\rangle/q^{\mathbb Z} \;\cong\; \mu_n \times \mathbb Z/n\mathbb Z
\]
The canonical subgroup $\mu_n$ is defined as
\[
C_n := \Phi_q\big(\mu_n(\overline{K_v})\big) \subset E[n](\overline{K_v})
\]
It is independent of the choice of $q^{1/n}$ and Galois-stable, unlike the complementary factor $\langle q^{1/n}\rangle/q^{\mathbb Z}$, which surjects onto the $n$-torsion of the component group $\Phi_v\cong \mathbb Z/v(q)\mathbb Z$.

If $v\nmid n$, then $C_n\cap\widehat E(\mathfrak m_v)=\{O\}$, where $E(\mathfrak m_v)$ is the formal group of $E/K_v$.
Indeed, in a formal parameter $z$ at $O$, multiplication
by $n$ is given by:
\[
  [n](z)=z\bigl(n+zh(z)\bigr),
  \qquad h(z)\in\mathcal O_v[[z]]
\]
For $z\in\mathfrak m_v$, the factor $n+zh(z)$ is a unit, so $[n](z)=0$ implies $z=0$.
Thus the formal group has no nonzero $n$-torsion.

\begin{lemma}
\label{lem:threefunction}
Let $H\subset E[3]$ be a cyclic subgroup of order $3$ defined over $K$.
Write $\phi:E\longrightarrow B=E/H$ for the quotient isogeny and
$\psi:B\longrightarrow E$ for its dual, so $\psi\phi=[3]$ and
$\phi\psi=[3]$. There is a degree-two function $f_H\in K(B)$
such that:
\[
 \divi f_H=(T')+(-T')-2(O_B),\qquad
 \ker\psi=\{O_B,T',-T'\}
\]
Its pullback $b_H=f_H\circ\phi$ satisfies:
\begin{equation}\label{eq:threepullback}
 \divi b_H=\sum_{T\in E[3]}(T)-3\sum_{T\in H}(T)
\end{equation}
At a split multiplicative place of residue characteristic strictly greater than $3$, suppose $H$ is not the canonical subgroup $\mu_3$
in the Tate uniformization. Then $v(b_H(Q))$ is independent of
$Q$ among all points for which $[3]Q$ is affine integral on the
minimal equation.
\end{lemma}

\begin{proof}
We first construct $f_H$ and compute the divisor of its
pullback.

Since $\psi$ is an isogeny of degree three and since $\operatorname{char}(K)=0$, its geometric kernel is given by $\ker\psi=\{O_B,T',-T'\}$, where $T'$ has order three.
Fix a Weierstrass model of $B$ over $K$, and denote by $x_B$ its $x$-coordinate function. Since $\psi$ is defined over $K$, the unordered pair $\{T',-T'\}$ is Galois-stable, and hence $x_B(T')=x_B(-T')\in K$. 
We define $f_H=x_B-x_B(T')\in K(B)$. We immediately check that $\operatorname{div}(f_H) =(T')+(-T')-2(O_B)$.
In particular, the associated morphism
$f_H:B\longrightarrow\mathbb P^1$ has degree two.

The isogeny $\phi$ is étale, since $K$ has characteristic zero.
Its geometric fibres therefore consist of three distinct
points, each with multiplicity one.
Moreover, $\phi^{-1}(O_B)=H$ and $\phi^{-1}(\ker\psi)=E[3]$.
Consequently $\phi^{-1}(\{T',-T'\})=E[3]\setminus H$ and pulling back the divisor of $f_H$ gives:
\[
\operatorname{div}(b_H) =\phi^*\operatorname{div}(f_H) =\sum_{T\in E[3]\setminus H}(T) -2\sum_{T\in H}(T) =\sum_{T\in E[3]}(T) -3\sum_{T\in H}(T)
\]

Fix a split multiplicative place $v$ satisfying the
hypotheses, and fix an extension of $v$ to
$\overline{K_v}$.
All valuations on finite extensions of $K_v$ will be
restrictions of this valuation, without renormalization.

Let $\mathcal W$ be the chosen minimal integral Weierstrass equation of $E/K_v$. This equation remains minimal after every finite extension $L/K_v$ (see the proof of \cite[Chapter VII, Proposition 5.4(b)]{AEC}).
Indeed, multiplicative reduction gives $v(c_4)=0$, which prevent any integral change of equation decreasing the discriminant valuation.
Moreover, for every finite extension $L/K_v$, a point of $E(L)\setminus\{O\}$ has integral affine coordinates on $\mathcal W$ if and only if it does not belong to $E_1(L)$, where $E_1(L)$ denotes the kernel of reduction to the origin on the minimal Weierstrass model.

By Tate uniformization, there exists $q\in k^\times$ with $v(q)>0$ and a group isomorphism:
\[
  \tau:\overline k^{\,\times}/q^{\mathbb Z}
  \xrightarrow{\sim}E(\overline k)
\]
We set $N=v(q)=v(\Delta_{\min})$.

Choose $\eta\in\overline k$ with $\eta^3=q$, and let
$\zeta$ be a primitive cube root of unity.
Then $E[3] = \bigl\{\tau(\zeta^i\eta^j):0\leq i,j\leq2\bigr\}$.

One can define the group homomorphism:
\begin{align*}
    c:E(\overline k) &\longrightarrow\mathbb R/N\mathbb Z \\
    \tau(u) &\longmapsto v(u)\pmod{N\mathbb{Z}}
\end{align*}
For $T_{i,j}:=\tau(\zeta^i\eta^j)$, we have $c(T_{i,j})=\frac{jN}{3}\pmod{N\mathbb Z}$. Hence the restriction of $c$ to $E[3]$ has image $A:=\left\{0,\frac N3,\frac{2N}{3}\right\} \subset\mathbb R/N\mathbb Z$, and each fibre contains exactly three points.
Its kernel is the canonical subgroup $\tau(\mu_3)$. Since, by hypothesis, $H\neq C_3$, and since both groups have order three, we have $H\cap C_3=\{O\}$.
It follows that $c|_H$ is injective, and hence is a bijection from $H$ onto $A$. In particular, each fibre of $c|_{E[3]}$ contains
exactly one point of $H$.

Write:
\[
  \operatorname{div}(b_H)=\sum_{T\in E[3]}e_T(T),
  \qquad
  e_T=
  \begin{cases}
    -2 & \text{if } T\in H\\
    1 & \text{if } T\notin H
  \end{cases}
\]
The preceding description yields:
\begin{equation}\label{eq:three-fibre-sums}
  \sum_{\substack{T\in E[3]\\c(T)=jN/3}}e_T
  =-2+1+1=0,
  \qquad j=0,1,2
\end{equation}

For $Z\in E(\overline k)\setminus\{O\}$, choose a finite
extension $L/k$ over which $Z$ is defined, and put:
\[
  d_v(Z)=
  \begin{cases}
    v\left(\frac{-x(Z)}{y(Z)} \right) & \text{if } Z\in E_1(L)\\
    0 & \text{if } Z\notin E_1(L)
  \end{cases}
\]
where $x,y$ are the coordinates of $\mathcal W$.
This definition does not depend on $L$, since the
equation remains minimal and the valuation is not
renormalized.

Let $B_2(t)=t^2-t+\frac16$ be the periodic second Bernoulli function.
For \(Z\in E_1(\bar{k})\setminus\{O\}\), the formal parameter \(t=-\frac{x}{y}\) satisfies \(v(x(Z))=-2v(t(Z))\) (see Chap. IV, \cite{AEC}), while \(d_v(Z)=0\) for \(Z\notin E_1(\bar{k})\). Hence, by Tate's local-height formula (see Chap. VI, \S4, \cite{AEC2}), a Néron function associated with \((O)\) is given by:
\begin{equation}\label{eq:three-neron-formula}
\lambda_v(Z)=d_v(Z)+\frac N2 B_2\left(\frac{c(Z)}N\right)
\end{equation}

For each \(T\), let \(t_{-T}\) denote translation by \(-T\). Since \(t_{-T}^*(O)=(T)\), the functoriality of Néron functions under translation implies that \(P\mapsto\lambda_v(P-T)\) is a Néron function associated with \((T)\).
By additivity, the sum:
\[
  P\longmapsto\sum_{T\in E[3]}e_T\lambda_v(P-T)
\]
is therefore a Néron function for $\operatorname{div}(b_H)$.
Finally, the principal-divisor property implies the existence of a constant $\gamma$, independent of $P$, such that:
\begin{equation}\label{eq:three-principal-formula}
  v(b_H(P)) = \gamma+\sum_{T\in E[3]}e_T\lambda_v(P-T),
  \qquad P\notin E[3]
\end{equation}

Let $Q\in E(\overline{K_v})$ be such that $[3]Q\neq O$
and $[3]Q$ has integral affine coordinates on $\mathcal W$.
Choose a finite extension $L/K_v$ containing $Q$ and $E[3]$.
Since $[3]Q\neq O$, the point $Q$ does not belong to
$E[3]$, so $b_H(Q)$ is defined and nonzero.

For every $T\in E[3]$, we have $d_v(Q-T)=0$. Indeed, if $Q-T$ belonged to $E_1(L)$, the subgroup property would give $[3]Q=[3](Q-T)\in E_1(L)$.
This is impossible because $[3]Q$ is a nonzero point with integral affine coordinates on the minimal equation.

Combining \eqref{eq:three-neron-formula} with
the fact that $d_v(Q-T)=0$, and using the homomorphism
property of $c$, we obtain:
\[
  \lambda_v(Q-T) = \frac N2\, B_2\left(\frac{c(Q)-c(T)}N\right)
\]
For fixed $Q$, this expression depends on $T$ only
through $c(T)$.
We may therefore write:
\begin{align*}
  \sum_{T\in E[3]}e_T\lambda_v(Q-T) = \frac N2\sum_{j=0}^2 B_2\left(\frac{c(Q)}N-\frac j3\right) \left( \sum_{\substack{T\in E[3]\\c(T)=jN/3}}e_T \right) =0
\end{align*}
by \eqref{eq:three-fibre-sums}.
Consequently, $v(b_H(Q))=\gamma$, with $\gamma$ which is independent of $Q$.
This concludes the proof.
\end{proof}

\begin{theorem}
\label{thm:three}
Let $E/K$ be an elliptic curve given by an integral Weierstrass equation, which is assumed to be minimal outside $S$, and let $H\subset E[3]$ be a cyclic subgroup defined over $K$. Fix an integer $m$ divisible by $12$. Suppose that, at every split multiplicative place $v\notin S$ where $H$ is canonical, one has:
\begin{equation}\label{eq:threeactive}
 mE(K_v)\subset E_0(K_v)
\end{equation}
Then:
\begin{equation}\label{eq:threebound}
 \#E(\OO_{K,S})\leq(3m)^{r+2}c_5^{r+3s} \leq(3mc_5^3)^{r+s+1}
\end{equation}
\end{theorem}

\begin{proof}
Write $E(K)=\bigcup_{j \in J} E_j$ for the partition of \(E(K)\) into cosets modulo \([3m]E(K)\). We may restrict to those cosets \(E_j\) for which \(E_j\cap E(\mathcal O_{K,S})\neq\emptyset\). For each such coset, set $\mathcal{I}=E(\mathcal O_{K,S})\cap E_j$ and choose a representative \(P_0\in \mathcal{I}\). We use notation and isogenies of
Lemma \ref{lem:threefunction}. Choose $U_0\in B(\bK)$ with
$\psi(U_0)=P_0$, and put $F=K(U_0)$, so $[F:K]\leq3$.
For $P=P_0+[3m]R_P$, we take:
\[
 U_P=U_0+m\phi(R_P),\qquad
 a_P=f_H(U_P)/f_H(U_0)
\]
Then $\psi(U_P)=P$, so none of these points lies in $\ker\psi$,
and all function values are nonzero and finite.

For the local comparison choose $Q_0$ with $\phi(Q_0)=U_0$
over a local extension and put $Q_P=Q_0+mR_P$. Thus
$[3]Q_P=P$ and $b_H(Q_P)=f_H(U_P)$.
Since $12 \mid m$, then, at good, additive and nonsplit multiplicative places, the local reduction classification in \cite[Chapter~IV]{AEC2} gives $mR_P\in E_0(K_v)$.
By \eqref{eq:threeactive}, the same holds at split places for which $H$ is canonical.
Lemma \ref{lem:local}, with $n=3$, gives equality of the two
valuations at all these places. At each remaining split place,
the last assertion of Lemma \ref{lem:threefunction} gives that equality.
Hence $a_P\in\OO_{F,S_F}^\times$.

Write $E(K) = \bigcup_{j \in J} E_j$, where $E_j$ runs over the classes of $E(K)$ modulo $3m_M E(K)$, and $|J|=\left|E(K)/3m_M E(K)\right|\leq (3m_M)^{r+2}$. Then, we apply Proposition \ref{prop:main} with $C=B$, $\rho=\mathrm{id}$, $\eta=\psi$, the degree-two function $f_H$, and, for $j \in J$, $I = E_j \cap E(\OKS)$. Thus $D=5$,
$[F:K]\leq3$ and the valuation rank is zero. We obtain that $\# (E_j \cap E(\OKS)) \leq c_5^{r+3s}$. Since $|J| \leq (3m)^{r+2}$, this give the first bound, and using $s \geq 1$, we deduce the second inequality.

\end{proof}

\begin{proposition}
\label{prop:explicitthree}
Let $t,d\in\OO_{K,S}$, with $td(1-27t)\ne0$, and suppose
$v(d)\in\{0,1\}$ for all $v\notin S$. Moreover, assume that $S$ contains the places above $2$ and $3$. Put $D_t=1-27t$ and set:
\begin{equation}\label{eq:Etwist}
 E_{t,d}:\quad y^2=x^3+dx^2+8d^2tx+16d^3t^2
\end{equation}
which are quadratic twists of the same elliptic curve $E_{t, 1} : y^2=x^3+x^2+8tx+16t^2$.
Fix $M\geq1$ and assume that, for each place $v \notin S$ such that $v(d)=0$ and such that $-3d$ is a square in the residue field, one has $v(D_t)\leq M$.

With $\ell_M=\lcm(12,1,\ldots,M)$, the specified equation is
minimal outside $S$ and satisfies:
\begin{equation}\label{eq:explicitthreebound}
 \#E_{t,d}(\OO_{K,S})\leq (3\ell_M)^{r+2}c_5^{r+3s} \leq(3\ell_Mc_5^3)^{r+s+1}
\end{equation}
In particular, the above bound holds with the simpler condition $0\leq v(D_t)\leq M$ outside $S$. In particular, for $M=1$ the bound is
\begin{equation}\label{eq:threeMone}
 \#E_{t,d}(\OO_{K,S}) \leq (36c_5^3)^{r+s+1}
\end{equation}
\end{proposition}

\begin{proof}
The equation with $d=1$ is obtained from:
\[
 y_0^2+x_0y_0+ty_0=x_0^3
\]
via the change of variables $x=4x_0$, $y=8y_0+4x_0+4t$. The line $y_0=0$ meets this cubic with multiplicity three at $(0,0)$, so this point has order three. Twisting by $d$ gives the Galois-stable subgroup:
\[
 H=\{O,(0,4td\sqrt d),(0,-4td\sqrt d)\}\subset E_{t,d}[3]
\]
The invariant formulas give
\begin{align}
 c_4&=16d^2(1-24t) &
 \Delta&=2^{12}d^6t^3D_t \label{eq:threeinvariants}\\
 c_6&=-64d^3(1-36t+216t^2) &
 j&=\frac{(1-24t)^3}{t^3D_t}
\end{align}

Fix $v\notin S$. One of the elements $t$ or $D_t$ is necessarily a $v$-unit.
If $d$ is a $v$-unit and $v(t)>0$, then $c_4$ is a unit and the
reduction is $I_{3v(t)}$. After an unramified extension making
$d$ a square, the nonzero points of $H$ reduce to the node
$(0,0)$. Thus $H$ is noncanonical at any split place of this kind.

If $d$ is a unit and $v(D_t)>0$, then $t$ and $1-24t$ are
units, giving type $I_{v(D_t)}$. Then, the split criterion
is that $-c_6$ be a square in the residue field. Substitution of
$t\equiv1/27$ gives:
\[
 -c_6\equiv(8d/9)^2(-3d)\pmod v
\]
If it is split, hypothesis of the proposition ensures that
its component order divides $\ell_M$. Otherwise its rational
component group has exponent at most $2$. If $d,t$ and $D_t$ are all
units, reduction is good. All these models are minimal, since
either $\Delta$ or $c_4$ is a unit.

Finally, if $v(d)=1$ and $tD_t$ is a unit, $v(\Delta)=6<12$
proves minimality. If $v(d)=1$ and $tD_t$ is not a unit,
$1-24t$ is a unit and $v(c_4)=2<4$, again proving minimality.
In either case the reduced cubic is $y^2=x^3$, so the reduction
is additive and the component group is killed by $12$.
The hypotheses of Theorem \ref{thm:three} are therefore satisfied with
$m=\ell_M$. This proves all asserted bounds.
\end{proof}

\begin{example}
    \label{ex:three}
    Let $n \in \N^*$, $2 \nmid n$. Let $a_n = \frac{2^{18n}-1}{27} \in \N^*$, and let $E_n/\Q$ be the elliptic curve given by the Weierstrass model: 
    $$E_{n} : y^2+xy-a_ny = x^3$$
    Then, the Weierstrass equation defining $E_n$ is globally minimal and semistable.
    
    Moreover, there exists absolute constants \(C \geq 2\), independant of $n$, such that, for every finite subset $ \{ \infty, 2, 3 \} \subseteq S \subseteq M_{\Q}$ with $s=|S|$, and denoting \(r_n=\rk_{\Z} E_n(\Q)\), the following inequality holds:
    \[
     \# E_n(\OO_{K, S}) \leq C^{r_n+1+s}
     \tag{3}
    \]
    Finally, setting $\sigma(E_n) = \frac{\log|\Delta_{\min}(E_n)|}{\log N(E_n)}$ the Szpiro ratio of $E_n$, the following assertions are equivalent:
    \begin{enumerate}
    \item The ratios \(\sigma(E_n)\) are uniformly bounded as \(n\) ranges over the positive odd integers.
    \item There exist constants \(c,\delta>0\) such that:
    \[
     \rad\!\left(\frac{2^{18n}-1}{27}\right)\ge c\,2^{\delta n}
     \qquad\text{for every positive odd integer }n.
    \]
    \end{enumerate}
\end{example}

\begin{proof}
We observe that \(2^{18}\equiv1\pmod{27}\), so that $a_n$ is an odd positive integer which satisfy $1+27a_n=2^{18n}$.
For the Weierstrass equation \(v^2+uv-a_nv=u^3\), a direct computation of the invariant formulas gives: 
\begin{align}
    \label{eq:invariants}
    c_4=1+24a_n,\qquad \Delta_{\min}(E_n)=-a_n^3\,2^{18n},\qquad N(E_n)=2\rad(a_n)
\end{align}
 At every prime dividing \(a_n\), the invariant
\(c_4\) is congruent to \(1\), and \(c_4\) is also odd. Consequently $\gcd(c_4,\Delta)=1$.

The integral Weierstrass equation defining $E_n$ is therefore globally minimal, with multiplicative reduction at every prime dividing \(\Delta\), and it has good reduction at every other prime. This proves the first part of the proposition. Each bad prime has conductor exponent \(1\), which proves \(N(E_n)=2\rad(a_n)\).

Set $t_n = -a_n$. The change of coordinates $x=4u$, $y=8v+4u-4a_n$ transforms the equation of \(E_n\) into:
\[
 E_{t_n,1}:\quad y^2=x^3+x^2-8a_nx+16a_n^2
\]
The change of variables preserve integrality of points, except for $p \in \{2, 3 \}$.

We keep the notation of Theorem \ref{prop:explicitthree}, and set $D_{t_n}=1-27t_n=2^{18n}$.
Thus \(t_n\) and \(d\) are \(S\)-integers,
\(t_ndD_{t_n}\ne0\), and, for every prime \(p\notin S\), $v_p(d)=0$ and $v_p(D_{t_n})=0$. 
Thus, applying Theorem \ref{prop:explicitthree} with \(M=1\) gives:
\[
 \#E_{t_n,1}(\OO_{K, S})\leq 36^{r_n+2}c_5^{r_n+3s}
\]
This prove the claimed bound.

It remains to prove the equivalence. From \eqref{eq:invariants}, one compute:
\begin{align}
    \label{eq:szpiroan}
     \sigma(E_n)= \frac{3\log a_n+18n\log2}{\log2+\log\rad(a_n)}
\end{align}

Furthermore:
\begin{align}
    \label{eq:logan}
    3\log a_n+18n\log2=72n\log2+O(1)
\end{align}
where the implied constant is absolute. If
\(\sigma(E_n)\le B\) for all positive odd \(n\), then \eqref{eq:szpiroan} and \eqref{eq:logan} give:
\[
 \log\rad(a_n) \geq \frac{72\log2}{B}\,n-O(1)
\]
This proves the assertion (ii), with \(\delta=72/B\) and a sufficiently small constant \(c>0\). Conversely, if there exist constants \(c,\delta>0\) such that:
    \[
     \rad\!\left(\frac{2^{18n}-1}{27}\right)\ge c\,2^{\delta n}
     \qquad\text{for every positive odd integer }n
    \]
then $\log2+\log\rad(a_n)\ge\delta n\log2+O(1)$.
Together with \eqref{eq:szpiroan}, this bounds \(\sigma(E_n)\) for every sufficiently
large odd \(n\). The remaining finitely many indices are absorbed
into the bound, proving the equivalence.

\end{proof}

\end{document}